\documentclass[11pt,letterpaper]{article}
\usepackage[T1]{fontenc}
\usepackage{lmodern}
\usepackage[margin=1in]{geometry}
\usepackage{amsmath,amssymb,amsthm}
\usepackage[numbers,sort&compress]{natbib}
\usepackage{microtype}
\usepackage[hidelinks]{hyperref}

\hypersetup{
  pdftitle={A characterization of compact mixed-integer convex representable sets},
  pdfauthor={Tong Xu, Linchuan Wei, Kim Yu},
  pdfsubject={Mixed-integer convex representability}
}
\theoremstyle{plain}
\newtheorem{theorem}{Theorem}[section]
\newtheorem{lemma}[theorem]{Lemma}
\newtheorem{proposition}[theorem]{Proposition}
\newtheorem{corollary}[theorem]{Corollary}
\theoremstyle{definition}
\newtheorem{example}[theorem]{Example}

\newcommand{\R}{\mathbb{R}}
\newcommand{\Z}{\mathbb{Z}}
\newcommand{\conv}[1]{\text{conv}\left({#1}\right)}
\DeclareMathOperator{\proj}{proj}
\newcommand{\aff}[1]{\text{aff}({#1})}

\title{A characterization of compact\\
mixed-integer convex representable sets}
\author{%
    Tong Xu\thanks{%
    Corresponding author. Industrial Engineering \& Management Science, Northwestern University, 2145 Sheridan Road, Evanston, Illinois 60208, U.S.A.
    Email: tongxu2027@u.northwestern.edu.
    ORCID: \href{https://orcid.org/0009-0008-2654-5152}{0009-0008-2654-5152}.}
  \and
   Linchuan Wei\thanks{%
    School of Data Science,
    The Chinese University of Hong Kong, Shenzhen,
    2001 Longxiang Road, Longgang District,
    Shenzhen, Guangdong 518172, China.
    Email: \href{mailto:linchuanwei@cuhk.edu.cn}{linchuanwei@cuhk.edu.cn}.
    ORCID: \href{https://orcid.org/0000-0003-1522-4501}{0000-0003-1522-4501}.}
  \and
  Kim Yu \thanks{%
    D\'epartement d'informatique et de recherche op\'erationnelle,
    Universit\'e de Montr\'eal,
    2920 Tour Rd, Montr\'eal, Quebec H3T 1N8, Canada.
    Email: kimyu@iro.umontreal.ca.
    ORCID: \href{https://orcid.org/0000-0002-0609-3645}{0000-0002-0609-3645}.}
}
\date{}

\begin{document}

\maketitle

\begin{abstract}
We prove that a compact set is mixed-integer convex representable if and only if it is a finite union of compact convex sets. Even when a formulation of a compact set has infinitely many feasible integer assignments, this compact set admits a finite convex decomposition. This resolves an open question of Lubin, Vielma, and Zadik. We extend this characterization to several classes of unbounded sets, including closed cones and epigraphs of lower semicontinuous functions bounded above on compact domains.
\end{abstract}



\section{Introduction}

Mixed-integer convex programming (MICP) is a powerful modeling tool that incorporates convex constraints and discrete variables. Given an arbitrary feasible set, it is natural to ask whether it admits an exact MICP formulation that allows both continuous and integer auxiliary variables. More precisely, following Lubin, Vielma, and Zadik \cite{LVZ2022}, let $p,d$ be nonnegative integers and let $M\subseteq\R^n\times\R^p\times\R^d$ be closed and convex. The set $M$ is an \emph{MICP formulation} of a given set $S\subseteq\R^n$ if
\begin{equation}
\label{eq:representation}
 S=\left\{x\in\R^n:\;\exists\;y\in\R^p,\ z\in\Z^d \text{ with }(x,y,z)\in M\right\}.
\end{equation}
Here, $x$ denotes the original decision variables, and $y$ and $z$ denote the continuous and integer auxiliary variables, respectively. A set is called \emph{MICP-representable} if it admits an MICP formulation. We call such a formulation \emph{binary} if $M\subseteq\R^n\times\R^p\times[0,1]^d$; that is, each discrete auxiliary variable is binary. We call it \emph{pure binary} if, in addition, $p=0$.

For a given MICP formulation, its \emph{index set} is the projection of $M$ onto $z$,
\[ I=\proj_z M
   =\left\{z\in\R^d:\;\exists\;(x,y)\in\R^n\times\R^p \text{ with }(x,y,z)\in M\right\}, \]
containing all attainable $z$ before integrality is imposed. At each
$z\in I$, the feasible values of $x$ form the set
\[
 A_z=\left\{x\in\R^n:\;\exists\;y\in\R^p\text{ with }(x,y,z)\in M\right\}.
\]
Each $A_z$ is convex because it is the projection of a convex slice of $M$, and $S=\bigcup_{z\in I\cap\Z^d}A_z$. If $S$ is compact and only finitely many integer assignments are feasible, the closures of the corresponding $A_z$ are compact convex subsets of $S$ whose union is $S$. This construction uses one piece for each feasible integer index $z$. These indices can be unbounded even when the feasible $x$-values form a compact set.

\emph{Must every compact MICP-representable set be a finite union of
compact convex sets?} Lubin, Vielma, and Zadik proved this decomposition
under a rationality assumption on the formulation and posed the question
in full generality~\cite{LVZ2022}.
Binary variables can encode any finite choice among compact convex
sets. An affirmative answer would therefore show that, for compact feasible
sets, MICP formulations whose discrete variables are binary have the same
modeling power as those that allow unbounded integer variables.

\paragraph{Related literature.}
A longstanding question in integer programming is which sets a given class of formulations can represent. Jeroslow and Lowe~\cite{JL1984} characterized the subsets of $\R^n$ that admit mixed-integer linear formulations with rational data. Del Pia and Poskin~\cite{DP2019} characterized the projections of mixed-binary feasible regions defined by linear inequalities and a single convex quadratic inequality. In bilevel linear programming, Basu, Ryan, and Sankaranarayanan~\cite{BRS2021} showed that formulations with integer variables only at the upper level represent exactly the finite unions of sets that admit mixed-integer linear formulations.

Allowing continuous auxiliary variables enlarges the class of sets that
binary MICP formulations can represent. With such variables, a set
admits a binary MICP formulation exactly when it is a finite union of
projections of closed convex sets~\cite[Proposition~1]{LZV2017}%
\cite[Proposition~4.2]{LVZ2022}. A pure binary formulation exists
exactly when the set is a finite union of closed convex sets with a
common recession cone, by Jeroslow's characterization~\cite{J1987} in
the form given by Lubin, Vielma, and Zadik~\cite[Proposition~4.1 and Appendix~B]{LVZ2022}. For nonempty compact convex pieces, the common recession cone is $\{0\}$. Assigning each piece a distinct binary label and taking the convex hull of the labeled pieces gives a compact pure binary formulation of their union.

For MICP-representable sets with unrestricted integer variables, Lubin,
Zadik, and Vielma gave a necessary condition based on pairwise midpoints~\cite[Lemma~2]{LZV2017} and proved a finite decomposition theorem under additional hypotheses. The authors imposed a rationality condition on the index set $I=\proj_z M$. They call a set $S$ \emph{rationally MICP-representable} if it admits a formulation in which every unbounded rational affine image of $I$ has a nonzero integer vector in its recession cone~\cite[Definitions~5.1--5.2]{LVZ2022}. If $S$ is closed and its convex subsets have uniformly bounded diameter, rational MICP representability implies that $S$ is a finite union of compact convex sets and closed periodic sets~\cite[Theorem~5.1]{LVZ2022}. For compact $S$, the diameter bound is automatic and boundedness rules out nonempty periodic pieces, so $S$ is rationally MICP-representable if and only if it is a finite union of compact convex sets~\cite[Proposition~5.4]{LVZ2022}.

Some simple MICP-representable sets admit formulations whose index sets fail this rationality condition. For example, the polyhedral formulation $|v-\sqrt{2}\,u|\le x\le1$, with $u,v$ integer, represents $[0,1]$ since $u=v=0$ is feasible throughout the interval. The index set is the unbounded strip $I=\{(u,v)\in\R^2:|v-\sqrt{2}\,u|\le1\}$, as in the strip construction of Lubin, Vielma, and Zadik~\cite{LVZ2022}. The strip contains an integer point for every integer $u$, yet its recession cone is the line spanned by $(1,\sqrt{2})$, which contains no nonzero integer vector.

Lubin showed that if a compact graph admits an MICP formulation satisfying this rationality condition, then the function is affine on each of finitely many convex sets covering its domain~\cite[Section~4.3.2]{Lubin2017Thesis}. He also considered a real-valued function $f$ on a compact domain $D$ whose closed epigraph admits a rational MICP formulation. He proved that the epigraph is a finite union of closed convex sets if there is a real $U\geq\sup_{x\in D}f(x)$ such that, for every $z\in I$ and every $(x,t)\in A_z$, the point $(x,U)$ also belongs to $A_z$~\cite[Section~4.3.3, Theorem~2]{Lubin2017Thesis}.

Even a rational MICP formulation can describe an unbounded set with infinitely many connected components of different shapes. Zadik, Lubin, and Vielma~\cite[Corollary~3.1]{ZLV2024} constructed such a formulation for a union of separated regular polygons with arbitrarily many sides. Each polygon is a connected component, so every convex subset of the union lies in one polygon and no finite convex decomposition exists. In a separate example, the pieces $A_z$ at feasible integer assignments of one formulation have infinitely many distinct recession cones~\cite[Lemma~2.1]{ZLV2024}.

\paragraph{Contributions and organization.} 
We prove that a compact set admits an MICP formulation if and only if it is a finite union of compact convex sets, without any rationality assumption on the formulation (Theorem~\ref{thm:compact}). For example, the compact set $\{0\}\cup\{1/k:k=1,2,\ldots\}$ contains no interval of positive length, so each of its convex subsets contains at most one point. Covering it requires infinitely many convex sets, which rules out an exact MICP formulation. For sets that satisfy the criterion, assigning a distinct binary label to each piece yields a compact pure binary formulation.

In Section~\ref{sec:compact}, we establish our main results and prove more generally that the closure of every bounded MICP-representable set is a finite union of compact convex sets. In Section~\ref{sec:unbounded-extensions}, we further extend the finite convex decomposition to three classes of unbounded sets, namely sums of a compact set and a closed convex cone, closed cones, and epigraphs of lower semicontinuous functions bounded above on compact domains.

\section{Compact representable sets as finite unions of convex sets}
\label{sec:compact}

Throughout, we regard $\R^0$ and $\Z^0$ as singleton sets and allow a finite union to be empty. We denote the closure and convex hull of any set  $A$ by $\overline A$ and $\conv{A}$, respectively.

\begin{theorem}[Compact-set characterization]\label{thm:compact}
Consider any compact set $S\subseteq\R^n$. The following statements are equivalent.
\begin{enumerate}
 \item[(1)] $S$ is MICP-representable.
 \item[(2)] $S$ is a finite union of compact convex sets.
 \item[(3)] There exist a nonnegative integer $d$ and a compact convex set
       $P\subseteq\R^n\times[0,1]^d$ such that
       \[
       S=\left\{x\in\R^n:\exists\;z\in\Z^d \text{ with }(x,z)\in P\right\}.
       \]
\end{enumerate}
\end{theorem}

To prove $(1)\Rightarrow(2)$, we must show that $S$ admits a finite convex decomposition even when its formulation has infinitely many nonempty integer slices, namely the sets $M\cap(\R^n\times\R^p\times\{z\})$ at feasible integer assignments $z$, where $M$ is the formulation \eqref{eq:representation}. To study these slices, we consider the index set $I=\proj_z M$, which consists of the values that $z$ can take before integrality is imposed. We then use the following definition to measure the \emph{width} of $I$ in integer directions. For a nonempty set $I\subseteq\R^d$ and a vector $a\in\R^d$, its \emph{width in direction $a$} is given by
\[
 w_a(I)=\sup\left\{a^\top(u-v):u,v\in I\right\}\in[0,+\infty].
\]
We study the width of $I$ because if $w_a(I)<\infty$ for some nonzero integer vector $a$, then $a^\top z$ ranges over only finitely many integer values over $z\in I\cap\Z^d$. We can then split the formulation by these values and, after a change of integer coordinates, eliminate one integer variable in each resulting formulation.

Suppose instead that $I$ is full-dimensional and has infinite width in every nonzero integer direction. Every translate of $\varepsilon I$ with $\varepsilon>0$ has the same property and therefore contains an integer point by Khinchin's flatness theorem~\citep{HOW2019,KL1988}.

\begin{lemma}[Khinchin's flatness theorem]\label{lem:flatness}
For $d\ge1$, let $I\subseteq\R^d$ be a full-dimensional convex set. If $I\cap\Z^d=\varnothing$, then $w_a(I)<\infty$ for some $a\in\Z^d\setminus\{0\}$.
\end{lemma}

Projecting out the continuous auxiliary variables in \eqref{eq:representation} gives a convex set that need not be closed. We therefore work with an arbitrary convex set $C\subseteq\R^n\times\R^d$. Following our notation convention, let $I=\proj_z C$ be its index set and let
\[
 T=\{x\in\R^n:\exists\; z\in\Z^d\text{ with }(x,z)\in C\}
\]
be the set of $x$-values attained at integer indices $z\in I\cap\Z^d$. The next lemma identifies two alternative sufficient conditions under which the feasible integer indices lie on finitely many parallel hyperplanes with an integer normal. Restricting $C$ to each hyperplane then reduces the number of integer variables by one.

\begin{lemma}
\label{lem:dimension-reduction}
Let $d\ge1$. Suppose $C$ is convex and $T\ne\varnothing$. If either (i) $w_a(I)<\infty$ for some $a\in\Z^d\setminus\{0\}$, or (ii) $\dim(\aff{I})<d$, then there exist a finite set $J\subseteq\Z$ and convex sets $C_k\subseteq\R^n\times\R^{d-1}$, $k\in J$, such that
\[
 T=\bigcup_{k\in J}\left\{x\in\R^n:\exists\; v\in\Z^{d-1}\text{ with }(x,v)\in C_k\right\}.
\]
\end{lemma}

\begin{proof}
We seek an integer coordinate $a^\top z$ that takes only finitely many
values on $I\cap\Z^d$. Under~(i), the values of $a^\top z$ on $I$ lie in a bounded interval. Only the finitely many integers in this interval can occur at integer indices.

Under~(ii), choose $z_0\in I\cap\Z^d$, which exists because $T\ne\varnothing$. Since \(\dim(\operatorname{aff}(I))<d\), the differences \(z-z_0\) for \(z\in I\cap\mathbb Z^d\) span a linear space of dimension \(r<d\). Choose a basis \(b_1,\ldots,b_r\) from these differences. The homogeneous system \(b_i^\top a=0\), \(i=1,\ldots,r\), has integer coefficients and fewer equations than unknowns, so it admits a nonzero rational solution. Clearing denominators gives a nonzero integer vector \(a\). By construction, \(a^\top(z-z_0)=0\) for every \(z\in I\cap\mathbb Z^d\). Thus \(a^\top z=a^\top z_0\), so a single value suffices.

In either case, divide $a$ by the greatest common divisor of its coordinates to make it primitive, and let $J=\{a^\top z:z\in I\cap\Z^d\}$. To make \(a^\top z\) the first coordinate of an integer-preserving change of variables, we construct a unimodular matrix $U$ with \(a^\top\) as its first row. Since \(a\) is primitive, the Euclidean algorithm yields a unimodular matrix \(E\) such that \(a^\top E=e_1^\top\). Therefore, \(U=E^{-1}\) is unimodular and has first row \(a^\top\). Thus $z\mapsto Uz=(k,v)$ is a bijection of $\Z^d$ with $\Z\times\Z^{d-1}$ whose first coordinate is $k=a^\top z$.

For each $k\in J$, define
\[
 C_k=\{(x,v)\in\R^n\times\R^{d-1}: (x,U^{-1}(k,v))\in C\}.
\]
Each $C_k$ is convex as the inverse image of $C$ under the affine map
$(x,v)\mapsto(x,U^{-1}(k,v))$. By the lattice bijection, the outputs of
$C_k$ at integer $v$ are exactly the outputs of $C$ at integer indices
$z$ with $a^\top z=k$. Taking their union over $k\in J$ gives $T$.
\end{proof}

When the index set is full-dimensional and has infinite width in every nonzero integer direction, the dimension reduction in Lemma~\ref{lem:dimension-reduction} is no longer available. The next lemma shows that no further reduction is needed: under a boundedness assumption on the continuous projection, imposing integrality does not change its closure.

\begin{lemma}[Density of $T$ in $\proj_x C$]
\label{lem:integer-approximation}
Let $d\ge1$. Suppose $C$ is convex and $\proj_x C$ is bounded. If $I$ is full-dimensional and $w_a(I)=+\infty$ for all $a\in\Z^d\setminus\{0\}$, then $\overline T=\overline{\proj_x C}$. In particular, $\overline T$ is compact and convex.
\end{lemma}

\begin{proof}
Since $T\subseteq\proj_x C$, it suffices to approximate each $x\in\proj_x C$ by outputs at integer indices. Fix such an $x$, choose $z$ with $(x,z)\in C$, and let $D=\operatorname{diam}(\proj_x C)<\infty$. For $0<\varepsilon<1$, convexity gives
\[
 C_\varepsilon=(1-\varepsilon)(x,z)+\varepsilon C\subseteq C.
\]
Every output of $C_\varepsilon$ has the form $x_\varepsilon=(1-\varepsilon)x+\varepsilon y$ for some $y\in\proj_x C$, so $\|x_\varepsilon-x\|_2=\varepsilon\|y-x\|_2\le\varepsilon D$.

It remains to find an integer index in $I_\varepsilon=\proj_z C_\varepsilon$. Since $I_\varepsilon=(1-\varepsilon)z+\varepsilon I$, it is full-dimensional and convex, and $w_a(I_\varepsilon)=\varepsilon w_a(I)=+\infty$ for every nonzero $a\in\Z^d$. Lemma~\ref{lem:flatness} therefore implies that $I_\varepsilon$ contains an integer point. Choose a pair in $C_\varepsilon$ at that index. Its output belongs to $T$ and lies within $\varepsilon D$ of $x$. Letting $\varepsilon$ decrease to zero proves density and hence $\overline T=\overline{\proj_x C}$. This closure is compact and convex because $\proj_x C$ is bounded and convex.
\end{proof}

In the next proposition, we combine the two previous lemmas to obtain the finite decomposition needed for Theorem~\ref{thm:compact}.

\begin{proposition}[Finite convex decomposition of $\overline T$]
\label{prop:bounded}
Let $d\ge0$ and suppose $C\subseteq\R^n\times\R^d$ is convex. If $T$ is bounded, then $\overline T$ is a finite union of compact convex sets.
\end{proposition}
We note that $C$ need not be closed in this proposition. 

\begin{proof}
If $T=\varnothing$, the empty union suffices. Assume $T\ne\varnothing$ and induct on the number $d$ of integer coordinates. When $d=0$, $T=\proj_x C$ is bounded and convex, so its closure is compact and convex.

Suppose $d\ge1$ and the result holds for $d-1$ integer coordinates. Choose a closed ball $B\subseteq\R^n$ containing $T$, and set
\[
 \widetilde C=C\cap(B\times\R^d),\qquad \widetilde I=\proj_z\widetilde C.
\]
Every $(x,z)\in C$ with $z\in\Z^d$ satisfies $x\in T\subseteq B$. Thus the convex set $\widetilde C$ still has $T$ as its set of outputs at integer indices, and its entire projection $\proj_x\widetilde C$ is bounded.

If $\widetilde I$ is full-dimensional and has infinite width in every nonzero integer direction, Lemma~\ref{lem:integer-approximation} gives $\overline T=\overline{\proj_x\widetilde C}$, a single compact convex set.

In the remaining case, $\dim(\aff{\widetilde I})<d$ or $w_a(\widetilde I)<\infty$ for some $a\in\Z^d\setminus\{0\}$. Lemma~\ref{lem:dimension-reduction} applied to $\widetilde C$ gives $T=\bigcup_{k\in J}T_k$, where $J$ is finite and each $T_k$ is the set of outputs at integer indices of a convex set $C_k\subseteq\R^n\times\R^{d-1}$. Each $T_k$ lies in the bounded set $T$, so the induction hypothesis expresses $\overline{T_k}$ as a finite union of compact convex sets. Since $J$ is finite, taking closures gives $\overline T=\bigcup_{k\in J}\overline{T_k}$, as required.
\end{proof}

With the previously established results, we now formally prove Theorem~\ref{thm:compact}. 
\begingroup
\renewcommand{\proofname}{Proof of Theorem~\ref{thm:compact}}
\begin{proof}
$(1)\Rightarrow(2)$. Let $M$ be an MICP formulation of $S$ and project out the continuous auxiliary variables to obtain $C=\proj_{x,z} M$. This set is convex, and equation~\eqref{eq:representation} identifies $S$ as its set of outputs at integer indices. Since $S$ is bounded, Proposition~\ref{prop:bounded} expresses $\overline S$ as a finite union of compact convex sets. Compactness gives $\overline S=S$, proving~(2).

$(2)\Rightarrow(3)$. If $S=\varnothing$, take $d=0$ and $P=\varnothing$. Otherwise, write $S=\bigcup_{i=1}^N Q_i$ with each $Q_i$ nonempty, compact, and convex. Let $d=\lceil\log_2 N\rceil$ and assign each $Q_i$ a distinct label $b_i\in\{0,1\}^d$. This uses no binary variables when $N=1$. Adapting the disjunctive formulation in \cite[Proposition~4.1]{LVZ2022} to these binary labels, we define
\[
 P=\conv{\bigcup_{i=1}^N (Q_i\times\{b_i\})}.
\]
$P$ is compact as the convex hull of a finite union of compact sets. Since the cube $[0,1]^d$ is convex and contains every label, $P\subseteq\R^n\times[0,1]^d$.

By construction, $(x,b_i)\in P$ for every $x\in Q_i$. Conversely, let $(x,z)\in P$ with $z\in\Z^d$. Since $z$ is a vertex of the cube, only points with label $z$ can have positive weight in a convex combination of labeled points yielding $(x,z)$. Thus $x$ is a convex combination of points from a single $Q_i$. By convexity, $x\in Q_i\subseteq S$, proving~(3).

$(3)\Rightarrow(1)$. Take $M=P$ and $p=0$ in equation~\eqref{eq:representation}. Since $P$ is compact and convex, it is a closed convex formulation set for $S$.
\end{proof}
\endgroup

The closedness assumption in Theorem~\ref{thm:compact} is essential. Lubin, Zadik, and Vielma~\cite[Example~3]{LZV2017Regularity} give a countable MICP-representable set dense in $[0,1]$. Each of its convex subsets contains at most one point, so the set admits no finite convex decomposition.

Vielma~\cite{Vielma2015} gives a polyhedral criterion for representing the graph of a continuous function on a bounded domain. A rational mixed-binary linear formulation exists exactly when finitely many rational polytopes cover the domain and the function is rational affine on each. The next corollary shows that mixed-integer convex formulations allow compact convex pieces on compact domains. It holds without the rationality assumption on the index set used by Lubin, Zadik, and Vielma~\cite{LZV2017Regularity}.

\begin{corollary}[Compact-graph characterization]
\label{cor:compact-graphs}
Let $D\subseteq\R^n$ be a nonempty and compact set, and let $f:D\to\R$ be continuous. We denote the graph of $f$ over $D$ by
\[
 \Gamma_f=\{(x,f(x)):x\in D\}.
\]
The following statements are equivalent.
\begin{enumerate}
 \item[(1)] $\Gamma_f$ is MICP-representable.
 \item[(2)] For some positive integer $N$, there are nonempty compact convex sets
       $D_i\subseteq D$, vectors $a_i\in\R^n$, and scalars $\beta_i\in\R$ for $i=1,\dots, N$, such that $D=\bigcup_{i=1}^N D_i$, and $f(x)=a_i^\top x+\beta_i$ over $x\in D_i$ for all $i=1,\ldots,N$.
 \item[(3)] $\Gamma_f$ is pure binary MICP-representable.
\end{enumerate}
\end{corollary}

\begin{proof}
$(1)\Rightarrow(2)$. The graph $\Gamma_f$ is compact as the continuous image of $D$ under $x\mapsto(x,f(x))$. By~(1) and Theorem~\ref{thm:compact}, we may write $\Gamma_f=\bigcup_{i=1}^N Q_i$ with each $Q_i$ nonempty, compact, and convex. The projections $D_i=\proj_x Q_i$ are compact and convex and cover $D$. For $x,y\in D_i$, both $(x,f(x))$ and $(y,f(y))$ lie in $Q_i$. The segment joining them lies in $Q_i\subseteq\Gamma_f$, so
\[
 f((1-t)x+ty)=(1-t)f(x)+tf(y),\qquad\forall\; 0\le t\le1.
\]

Thus $f$ is affine on $D_i$ and extends uniquely to an affine function on $\aff{D_i}$. Extending its linear part to $\R^n$ gives $f(x)=a_i^\top x+\beta_i$ for every $x\in D_i$, as required in~(2).

$(2)\Rightarrow(3)$. The affine map $x\mapsto(x,a_i^\top x+\beta_i)$ takes each $D_i$ to a compact convex subset of $\Gamma_f$. These images cover $\Gamma_f$ because the $D_i$ cover $D$. Theorem~\ref{thm:compact} therefore gives a pure binary MICP formulation of $\Gamma_f$.

$(3)\Rightarrow(1)$ follows from the definition of a pure binary MICP formulation.
\end{proof}

Adding the upward vertical ray to the compact graph in Corollary~\ref{cor:compact-graphs} gives an unbounded set, the epigraph. When can a compact part of an unbounded MICP-representable set determine a finite convex decomposition of the whole? In Section~\ref{sec:unbounded-extensions}, we find a compact truncation to which Theorem~\ref{thm:compact} applies. We then recover the full set by extending each convex piece, either by adding a fixed closed convex cone or by taking all nonnegative multiples of its points.

\section{Extensions to structured unbounded sets}
\label{sec:unbounded-extensions}

We first consider sets of the form \(A+K\), where \(A\) is compact and \(K\) is a closed convex cone. We then turn to closed cones and finally to epigraphs over compact domains. Throughout this section, a cone is a nonempty set closed under multiplication by scalars in \(\mathbb R_+=[0,\infty)\).

For sets $A,B\subseteq\R^n$, their Minkowski sum is $A+B=\{a+b:a\in A,\ b\in B\}$. For a nonempty closed convex set $Q\subseteq\R^n$, its \emph{recession cone} $\operatorname{rec}(Q)$ consists of the directions $v\in\R^n$ such that $q+tv\in Q$ for every $q\in Q$ and $t\ge0$.

\begin{theorem}[Representability of a compact set plus a closed convex cone]
\label{thm:compact-core-cone}
Let $A\subseteq\R^n$ be nonempty and compact, let $K\subseteq\R^n$ be a closed convex cone, and set $S=A+K$. Then $S$ is MICP-representable if and only if there exist nonempty compact convex sets $Q_1,\ldots,Q_N$ such that
\begin{equation}
\label{eq:compact-core-union}
 S=\bigcup_{i=1}^N(Q_i+K).
\end{equation}
Each piece $Q_i+K$ has recession cone $K$.
\end{theorem}

\begin{proof}
Suppose \(S\) is MICP-representable. To apply Theorem~\ref{thm:compact}, we seek a compact truncation \(T\) satisfying \(T+K=S\). Choose a closed ball \(B\) containing \(A\) and set \(T=S\cap B\). Every \(a\in A\) lies in \(B\) by construction and in \(S\) because \(a=a+0\). Thus \(a\in T\), so every \(x=a+k\in A+K\) also belongs to \(T+K\). For the reverse inclusion, \(T\subseteq S\) gives \(T+K\subseteq S+K=S\), since \(K+K=K\).

Since \(A\) is compact and \(K\) is closed, \(S=A+K\) is closed, so \(T=S\cap B\) is compact. Adding \(x\in B\) to an MICP formulation of \(S\) gives one for \(T\). By Theorem~\ref{thm:compact}, \(T=\bigcup_{i=1}^N Q_i\) for nonempty compact convex sets \(Q_i\). Adding \(K\) gives \(S=T+K=\bigcup_{i=1}^N(Q_i+K)\).

Conversely, suppose \eqref{eq:compact-core-union} holds. Since each $Q_i$ is compact, Rockafellar's sum rule~\cite[Corollary~9.1.2]{Rockafellar1970} shows that $Q_i+K$ is closed and convex with recession cone $\operatorname{rec}(Q_i)+\operatorname{rec}(K)=\{0\}+K=K$. The disjunctive formulation in \cite[Proposition~4.1]{LVZ2022} thus gives an MICP formulation for their union $S$.
\end{proof}

Theorem~\ref{thm:compact} shows that every compact MICP-representable set is a finite union of compact convex sets and admits a pure binary formulation. We now ask which of these conclusions extend to MICP-representable closed cones.

\begin{theorem}[Closed-cone characterization]
\label{thm:closed-cones}
Let $S\subseteq\R^n$ be a nonempty closed cone. Then $S$ is MICP-representable if and only if it is a finite union of closed convex cones. Moreover, $S$ admits a pure binary MICP formulation if and only if it is convex.
\end{theorem}

\begin{proof}
Suppose $S$ is MICP-representable. Let $B$ be the closed unit ball about the origin. Adding $x\in B$ to a formulation of $S$ represents the compact set $S\cap B$. By Theorem~\ref{thm:compact}, we may write $S\cap B=\bigcup_{i=1}^N Q_i$ with each $Q_i$ nonempty, compact, and convex.

Every point of $S$ is a nonnegative multiple of a point in $S\cap B$, so
\[
 S=\R_+(S\cap B)=\bigcup_{i=1}^N \R_+Q_i.
\]
Each $\R_+Q_i$ is a convex cone because $Q_i$ is convex. Taking closures in this finite union gives $S=\bigcup_{i=1}^N\overline{\R_+Q_i}$, since $S$ is closed. Conversely, the disjunctive formulation in \cite[Proposition~4.2]{LVZ2022} gives a binary MICP formulation for any finite union of closed convex cones.

Now suppose $M\subseteq\R^n\times[0,1]^d$ is a pure binary formulation of $S$. Since $0\in S$, choose $b\in\{0,1\}^d$ with $(0,b)\in M$. We show that this label represents all of $S$. Fix $x\in S$. For each integer $k\ge1$, the multiple $kx$ belongs to $S$, so choose a binary label $b_k$ with $(kx,b_k)\in M$. By convexity, the point a fraction $1/k$ of the way from $(0,b)$ to $(kx,b_k)$ lies in $M$. Its first coordinate is $x$, and its second coordinate $b+(b_k-b)/k$ tends to $b$ because the labels $b_k$ are bounded. Thus $(x,b)\in M$ by closedness. Since every point represented at the binary label $b$ belongs to $S$, we have $S=\{x:(x,b)\in M\}$. This slice is convex. Conversely, a closed convex $S$ is itself a formulation with no auxiliary variables.
\end{proof}

The union $S$ of the two nonnegative coordinate rays in $\R^2$ illustrates
both conclusions of Theorem~\ref{thm:closed-cones}. Truncating the rays at
unit length gives two compact segments whose union admits a pure binary
formulation by Theorem~\ref{thm:compact}. Each full ray is a closed convex
cone, so the disjunctive formulation used above gives a binary MICP
formulation of $S$. To see why a continuous auxiliary variable is necessary,
observe that $(1,0)$ and $(0,1)$ belong to $S$, while their midpoint
$(1/2,1/2)$ lies on neither ray. Thus $S$ is a nonconvex closed cone, and
Theorem~\ref{thm:closed-cones} rules out a pure binary formulation.

For $g:\R^n\to\R\cup\{+\infty\}$, write
$\operatorname{dom}g=\{x:g(x)<+\infty\}$ for its domain and
$\operatorname{epi}(g)=\{(x,t)\in\R^{n+1}:t\ge g(x)\}$ for its epigraph.
For finitely many such functions $g_1,\ldots,g_N$, the identity
\[
 \operatorname{epi}\!\left(\min_{1\le i\le N}g_i\right)
 =\bigcup_{i=1}^N\operatorname{epi}(g_i)
\]
gives a finite decomposition into closed convex sets whenever the $g_i$
are closed and convex.

\begin{theorem}[Compact-domain epigraph characterization]
\label{thm:compact-domain-epigraph}
Let $D\subseteq\R^n$ be nonempty and compact, and let $f:D\to\R$ be lower semicontinuous and bounded above. Extend $f$ by $+\infty$ outside $D$. Then $\operatorname{epi}(f)$ is MICP-representable if and only if there are finitely many proper closed convex functions $g_1,\ldots,g_N:\R^n\to\R\cup\{+\infty\}$ such that
\[
 f(x)=\min_{1\le i\le N}g_i(x) \qquad\text{for every }x\in\R^n.
\]
\end{theorem}

\begin{proof}
Suppose $E=\operatorname{epi}(f)$ is MICP-representable. Fix a real $U\ge\sup_D f$ and truncate $E$ at height $U$ to obtain
\begin{equation}\label{eq:epigraph-cap}
 C_U=\{(x,t):x\in D,\ f(x)\le t\le U\}.
\end{equation}
Lower semicontinuity of $f$ on the compact set $D$ gives a finite minimum $L$ and makes $C_U$ a closed subset of $D\times[L,U]$. Thus $C_U$ is compact. Adding $t\le U$ to a formulation of $E$ gives one for $C_U$, so Theorem~\ref{thm:compact} yields $C_U=\bigcup_{i=1}^N Q_i$ with each $Q_i$ nonempty, compact, and convex.

For each $i$, let $g_i(x)$ be the lowest height $t$ with $(x,t)\in Q_i$, and set $g_i(x)=+\infty$ if no such point exists. Compactness of $Q_i$ ensures that the minimum is attained whenever it is finite. For $x\in D$, every such height is at least $f(x)$, and some $Q_i$ contains $(x,f(x))$ because the pieces cover $C_U$. Thus $f(x)=\min_i g_i(x)$ on $D$. Outside $D$, all these functions equal $+\infty$.

Let $V=\{(0,s)\in\R^n\times\R:s\ge0\}$. Adding $V$ to $Q_i$ keeps $x$ fixed and includes every height at or above $g_i(x)$ wherever $g_i(x)$ is finite. Hence $\operatorname{epi}(g_i)=Q_i+V$. This sum is convex and is closed because $Q_i$ is compact and $V$ is closed. Thus $g_i$ is closed and convex, and it is proper because $Q_i$ is nonempty.

Conversely, suppose $f=\min_i g_i$ on $\R^n$ for finitely many proper closed convex functions $g_i$. Then $E=\bigcup_i\operatorname{epi}(g_i)$. Since $f=+\infty$ outside $D$, each $\operatorname{dom}g_i$ lies in $D$. Every recession direction of $\operatorname{epi}(g_i)$ must keep $x$ fixed, since moving indefinitely in any nonzero $x$-direction would leave the bounded set $D$. At each $x\in\operatorname{dom}g_i$, the feasible heights are exactly $t\ge g_i(x)$, so a recession direction can increase the height or leave it unchanged. Thus the recession cone is $V$. Since these closed convex epigraphs share a recession cone, their union $E$ admits a pure binary MICP formulation by \cite[Proposition~4.1]{LVZ2022}.
\end{proof}

In Theorem~\ref{thm:compact-domain-epigraph}, the upper bound on $f$ ensures that the compact cap in \eqref{eq:epigraph-cap} contains the entire graph of $f$. Without this bound, an MICP-representable epigraph can fail to admit a finite convex decomposition even when $D=[0,1]$.

\begin{example}
\label{prop:unbounded-epigraph}
Define $f:[0,1]\to\R$ by $f(0)=0$ and $f(x)=\lceil1/x\rceil$ for $0<x\le1$. This function is lower semicontinuous on its compact domain and unbounded above. Its epigraph $E$ is MICP-representable and cannot be written as a finite union of convex sets.
\end{example}

\begin{proof}
On $(0,1]$, $f$ is lower semicontinuous because $x\mapsto1/x$ is continuous and the ceiling function is lower semicontinuous. Since $f(x)\to+\infty$ as $x\downarrow0$, $f$ is unbounded above and is also lower semicontinuous at $0$.

Let $p_j=(1/j,j)\in E$ for each integer $j\ge1$. For $j<\ell$, the segment from $p_j$ to $p_\ell$ crosses height $j+\tfrac12$ at a point with $1/\ell<x<1/j$. There $f(x)=\lceil1/x\rceil\ge j+1$, so the point lies outside $E$. Each convex subset of $E$ therefore contains at most one $p_j$, ruling out a finite convex cover.

It remains to show that \(E\) is MICP-representable. Introduce a binary variable \(b\) to distinguish \(x=0\) from \(x>0\), and a nonnegative integer \(k\) to enforce the ceiling. Impose the constraints
\begin{equation}\label{eq:unbounded-epigraph-lift}
 0\le x\le b,\qquad k\le t,\qquad b^2\le xk.
\end{equation}
When $b=0$, the constraints force $x=0$ and $t\ge0$, and taking $k=0$ makes every such pair feasible. When $b=1$, they reduce to $0<x\le1$ and $1/x\le k\le t$. Such an integer exists exactly when $t\ge\lceil1/x\rceil$. The continuous relaxation is closed and convex because $b^2\le xk$ with $x,k\ge0$ is a rotated second-order cone constraint.
\end{proof}




\section*{Statements and Declarations}

\noindent\textbf{Funding.}
L. Wei was supported by The Chinese University of Hong Kong,
Shenzhen (UDF01003946), and K. Yu by the Natural Sciences and
Engineering Research Council of Canada (RGPIN-2024-05059).

\noindent\textbf{Competing interests.}
The authors declare no conflicts of interest relevant to this article.

\noindent \textbf{Use of AI.} The authors used GPT to assist with reviewing the manuscript, refining its exposition, and preparing the bibliography. They reviewed all AI-assisted material and take full responsibility for the manuscript.

\bibliographystyle{spmpsci}
\bibliography{references}

\end{document}